\documentclass[11pt,a4paper]{article}
\usepackage[T1]{fontenc}
\usepackage{lmodern,amsmath,amssymb,amsthm,booktabs,caption,microtype}
\usepackage[a4paper,top=25mm,bottom=25mm,left=28mm,right=28mm]{geometry}
\usepackage[hidelinks,bookmarksnumbered=true]{hyperref}
\hypersetup{pdftitle={Four independent word equations in three variables for which every triple has a nonperiodic solution},pdfauthor={Rikuya Hamai},
 pdfsubject={Combinatorics on words},pdfkeywords={word equations, independent systems, nonperiodic solutions}}
\newtheorem{theorem}{Theorem}
\newtheorem{lemma}{Lemma}[section]
\newcommand{\eps}{\varepsilon}
\newcommand{\word}[1]{\text{\ttfamily #1}}
\newcommand{\IS}{\operatorname{IS}}
\newcommand{\Sol}{\operatorname{Sol}}
\newcommand{\doi}[1]{\href{https://doi.org/#1}{\nolinkurl{#1}}}
\title{\LARGE Four independent word equations in three variables\\
 for which every triple has a nonperiodic solution}
\author{Rikuya Hamai\\[.3em]
 {\small Department of Information Science and Technology, Kyushu University, Fukuoka, Japan}\\
 {\small\href{mailto:hamai.rikuya.226@s.kyushu-u.ac.jp}{\texttt{hamai.rikuya.226@s.kyushu-u.ac.jp}}\enspace
 \href{https://orcid.org/0009-0006-9575-3911}{ORCID 0009-0006-9575-3911}}}

\date{}
\begin{document}
\maketitle
\vspace{-\baselineskip}
\begin{abstract}
We construct an independent system of four constant-free word equations in
three variables. Each of its four three-equation subsystems is independent
and has a nonperiodic common solution. This construction disproves the
conjectured maximum sizes of three in general and two when a nonperiodic
common solution is required. The result for triples answers a question
implicit in the 1983 work of Culik~II and Karhum\"aki and stated explicitly
by Karhum\"aki in 2000.
For each equation we give a nonperiodic substitution with nonempty images
that fails that equation and satisfies the other three. The same construction
therefore gives both lower bounds in the free semigroup and in the free monoid.
We also have an argument that the maximum size is four in general and
three when a nonperiodic common solution is required. 
We plan to include the proof in the next version of this paper.
\end{abstract}

\section{Introduction}\label{sec:intro}

We consider word equations whose two sides are words over the three
variables \(x,y,z\). A common solution of a set of equations assigns
a word to each variable so that the two sides of every equation become
equal. The set of equations is independent if deleting any one of them
strictly enlarges its set of common solutions. A solution is nonperiodic
if the three assigned words cannot all be written as powers of a single word.
Following Karhum\"aki and Saarela~\cite{KS11}, we write \(\IS(3)\) for the
maximum size of an independent system on these three variables over the
free monoid and \(\IS'(3)\) for the corresponding maximum among systems
with a nonperiodic common solution. Examples in~\cite[Section~5]{KS11}
give the lower bounds \(\IS(3)\ge3\) and \(\IS'(3)\ge2\).

The question whether three independent equations can have a nonperiodic
common solution is implicit in work of Culik~II and Karhum\"aki~\cite{CK}
and was stated explicitly for the free semigroup by
Karhum\"aki~\cite[Problem~3]{Kar00}.
Harju and Nowotka~\cite{HN03} showed that every equation in such a
free-semigroup triple must be balanced, meaning that each variable occurs
equally often on the two sides. Czeizler and Karhum\"aki~\cite{CzK07} and
Czeizler and Plandowski~\cite{CzP09} ruled out triples under additional
restrictions.

Saarela~\cite[Theorem~3]{Sa19} records the upper bound \(\IS(3)\le18\),
and Nowotka and Saarela~\cite[Theorem~7.2]{NS22} prove \(\IS'(3)\le17\).
The conjectured values discussed in these works are \(\IS(3)=3\) and
\(\IS'(3)=2\), respectively.

We disprove both conjectures by constructing four independent equations
such that any three of them have a nonperiodic common solution. This gives
\[
  \IS(3)\ge4,\qquad \IS'(3)\ge3 .
\]
The substitutions in the construction assign nonempty words to all
variables, so both bounds also hold in the free semigroup.

\section{Definitions and main theorem}\label{sec:prelim}

An \emph{alphabet} is a finite nonempty set of letters. A \emph{word}
over an alphabet \(\Gamma\) is a finite sequence of its letters.
The concatenation \(uv\) is obtained by placing \(v\)
after \(u\). We write \(\eps\) for the empty word, \(|u|\) for the length
of \(u\), and \(u^k\) for the concatenation of \(k\) copies of \(u\),
with \(u^0=\eps\). Under concatenation, the set \(\Gamma^*\) of all words
forms the free monoid, and \(\Gamma^+=\Gamma^*\setminus\{\eps\}\) forms
the free semigroup.

Let \(V\) be a finite set of \emph{variables} and \(\Sigma\) an alphabet
of \emph{constants} disjoint from \(V\).
A \emph{word equation} is a pair of words \(L,R\in(V\cup\Sigma)^*\),
written \(L=R\). It is \emph{constant-free} if \(L,R\in V^*\).
A \emph{system} is a set \(S\) of word equations over the same \(V\) and
\(\Sigma\). A \emph{subsystem} of \(S\) is any subset of \(S\).

A \emph{substitution} assigns a word \(h(e)\in\Sigma^*\) to each variable
\(e\in V\). Set \(h(a)=a\) for every constant \(a\in\Sigma\). The rules
\(h(\eps)=\eps\) and \(h(uv)=h(u)h(v)\) extend \(h\) uniquely to a
morphism \(h:(V\cup\Sigma)^*\to\Sigma^*\).
It \emph{solves} an equation \(L=R\) if \(h(L)=h(R)\).
The \emph{common solutions} of \(S\) form the set
\[
 \Sol_\Sigma(S)=\{\,h\mid h(L)=h(R)\text{ for every }(L,R)\in S\,\},
\]
where \(h\) ranges over substitutions into \(\Sigma^*\).

A substitution \(h\) is \emph{periodic} if there is a word \(r\in\Sigma^+\)
such that, for every variable \(e\in V\), we have \(h(e)=r^{k_e}\) for
some integer \(k_e\ge 0\). Otherwise, \(h\) is \emph{nonperiodic}.
A substitution \(h\) is \emph{nonerasing} if \(h(e)\ne\eps\) for every
variable \(e\in V\).

A system \(S\) is \emph{independent} if
\[
  \Sol_\Sigma(S) \subsetneq \Sol_\Sigma(S\setminus\{E\})
  \qquad \text{for every } E\in S.
\]
Thus for each \(E\in S\) there is a substitution that solves all equations
in \(S\setminus\{E\}\) and fails \(E\). Such a substitution is a
\emph{witness} for \(E\).

For the rest of the paper, we consider constant-free systems and assume
that \(|\Sigma|\ge 2\). In the free semigroup, both sides of each equation
belong to \(V^+\), and all substitutions must be nonerasing.

\begin{theorem}\label{th:main}
There is an independent system \(S=\{E_1,E_2,E_3,E_4\}\) of four
constant-free word equations on the variables \(x,y,z\) such that each
subsystem \(S\setminus\{E_i\}\) is independent and has a nonperiodic common solution.
In fact, there are nonerasing, nonperiodic substitutions \(h_1,h_2,h_3,h_4\)
such that
\[
   h_i \text{ solves } E_j \quad\Longleftrightarrow\quad i\ne j
   \qquad (1\le i,j\le4).
\]
In particular, \(\IS(3)\ge4\) and \(\IS'(3)\ge3\). Both lower bounds
also hold in the free semigroup.
\end{theorem}

\section{Construction of the four equations}\label{sec:lower}
From now on, \(V=\{x,y,z\}\).
We construct the four equations of Theorem~\ref{th:main}. To show that all
four are needed, we give, for each equation, a substitution that fails that
equation and satisfies the other three. Removing the equation then adds
this substitution to the solution set. We choose all four substitutions to
be nonerasing and nonperiodic, so each one also gives a nonperiodic common
solution of the other three equations.

We first choose the four substitutions (Section~\ref{sec:subs}). We then
construct an equation for each of them, two in Section~\ref{sec:ends}
and two in Section~\ref{sec:middle}.

\subsection{Choice of substitutions}\label{sec:subs}
Choose distinct letters \(a,b\in\Sigma\). Each of our four substitutions sends
\(x\) to \(a\) and \(y\) to \(b\), so it is nonperiodic regardless of the image of \(z\).
We do the calculations with morphisms \(h:V^*\to\{x,y\}^*\) fixing \(x\) and \(y\).
Replacing \(x\) by \(a\) and \(y\) by \(b\) in each output word gives the
corresponding substitution into \(\Sigma^*\). This renaming preserves
equality and inequality of words.
For example, \(h(z)=xy\) gives the substitution \((x,y,z)\mapsto(a,b,ab)\).

For a word \(t\in V^*\), let \(Q\) put \(x\) before \(t\) and \(y\) after it.
Let \(F\) put a copy of \(t\) on each side of \(Q(t)\). Starting at \(xy\),
three iterations of \(F\) give the four candidates \(A,B,C,D\) for \(h(z)\).
\[
 Q(t)=xty,\qquad F(t)=tQ(t)t=t\,x\,t\,y\,t .
\]
\[
 A=xy,\quad B=F(A)=\underbrace{xy}_{A}\,x\,\underbrace{xy}_{A}\,y\,\underbrace{xy}_{A},
 \quad C=F(B),\quad D=F(C).
\]
Their lengths are \(2,8,26,80\), respectively, so all four substitutions are nonerasing.

Under \(x\mapsto a\) and \(y\mapsto b\), the words \(A\) and \(B\) give the two
nonempty solutions of the one-variable equation in Nowotka and
Saarela~\cite[Example~10]{NS18}.

\subsection[The equations for A and D]{The equations for \(A\) and \(D\)}\label{sec:ends}
The following lemma is a special case of the construction of Nowotka and Saarela~\cite[Lemma~9]{NS18}.
We apply it to the triples \((A,B,C)\) and \((B,C,D)\).

\begin{lemma}\label{ext:triple}
Fix \(h(x)=x,\ h(y)=y\). For \(t\in\{x,y\}^*\), put \(m=F(t)\).
Each of the three choices \(h(z)=t,\ h(z)=m,\ h(z)=F(m)\) satisfies the equation
\[
 G_m:\quad F(z)\,Q(m)\,m\,Q(z)\,F(m)
       = F(m)\,Q(z)\,m\,Q(m)\,F(z).
\]
\end{lemma}
\begin{proof}
Put \(s=F(m)=mQ(m)m\).
\begin{description}\setlength{\itemsep}{1pt}
\item[\(h(z)=t\).] Since \(F(t)=m\), the first three factors on the left
and the last three on the right give \(mQ(m)m=s\). Both sides equal \(sQ(t)s\).
\item[\(h(z)=m\).] Substituting \(F(m)=s\) gives \(sQ(m)mQ(m)s\) on both sides.
\item[\(h(z)=s\).] Expanding \(F(s)=sQ(s)s\) gives the two sides
\[
 sQ(s)\,\bigl(sQ(m)m\bigr)\,Q(s)s
 \qquad\text{and}\qquad
 sQ(s)\,\bigl(mQ(m)s\bigr)\,Q(s)s .
\]
Since \(s=mQ(m)m\), both parenthesized factors equal \(mQ(m)mQ(m)m\).\qedhere
\end{description}
\end{proof}

For \(t=A\) we have \(m=B\) and \(F(m)=C\), so Lemma~\ref{ext:triple}
shows that \(G_B\) holds at \(A,B,C\). Similarly, for \(t=B\) we have
\(m=C\) and \(F(m)=D\), so \(G_C\) holds at \(B,C,D\). We therefore set
\[
 E_A=G_C,\qquad E_D=G_B.
\]
\begin{lemma}[The two end equations]\label{lem:end-tests}
Fix \(h(x)=x,\ h(y)=y\). Among \(h(z)=A,B,C,D\), equation \(E_A\)
fails exactly at \(A\), and \(E_D\) fails exactly at \(D\).
\end{lemma}
\begin{proof}
By Lemma~\ref{ext:triple}, it remains to test \(E_A\) at \(h(z)=A\)
and \(E_D\) at \(h(z)=D\). Expand \(C=BxByB\) and \(D=CxCyC\).
At \(h(z)=A\), the two sides of \(E_A\) begin with \((BxB)x\) and \((BxB)y\),
respectively. At \(h(z)=D\), those of \(E_D\) begin with \((CxC)y\) and
\((CxC)x\). Since \(|B|=8\) and \(|C|=26\), the first mismatches are at
positions 18 and 54, respectively (Table~\ref{tab:lower}).
\end{proof}

\subsection[The equations for B and C]{The equations for \(B\) and \(C\)}\label{sec:middle}
We form the two sides of each remaining equation by inserting words
between successive letters of a fixed base word and at its two ends.
For our construction, the base word is \(W=c_1\cdots c_{72}\), obtained
by concatenating the two lines below. Here \(c_i\) is the \(i\)th letter of \(W\).
\[
\begin{gathered}
 \word{xyxxyyxyxxyxxyyxyyxxyyxyxxyxxyyxyyxx}\\[-1pt]
 \word{yyxxyxxyyxyyxyxxyyxxyxxyyxyyxyxxyyxy}
\end{gathered}
\]
Number the gaps of \(W\) from \(0\) to \(72\), with gap \(i\) after \(i\)
letters and gap \(0\) before \(c_1\). For \(u,v\in V^*\) and a set \(K\) of these gaps,
let \(P_K(u,v)\) be the word obtained by inserting \(u\) at the gaps in \(K\)
and \(v\) at every other gap. Thus, with \(g_i=u\) for \(i\in K\) and \(g_i=v\) otherwise,
\[
 P_K(u,v)=g_0\,c_1\,g_1\,c_2\,g_2\cdots c_{72}\,g_{72}.
\]
We use two choices of \(K\), denoted by \(I\) and \(J\).
With \([i,j]=\{i,i+1,\ldots,j\}\), take
\begin{equation}\label{eq:gap-sets}
 I=[0,17]\cup[19,24]\cup[34,37]\cup[39,54],\qquad J=\{72-i:i\in I\}.
\end{equation}
Thus \(J\) is obtained by reflecting the positions in \(I\). For example,
gaps 17 and 18 receive \(u,v\) in \(P_I(u,v)\) and \(v,u\) in \(P_J(u,v)\).
Use the words obtained from \(I\) and \(J\) to form the equation
\[
 \Phi(u,v)\colon\qquad
 \underbrace{P_I(u,v)}_{\text{left-hand side}}
 =
 \underbrace{P_J(u,v)}_{\text{right-hand side}} .
\]
Taking \(z\) as one of the inserted words gives
\[
\begin{array}{l@{\qquad}l}
 E_B=\Phi(C,z) & P_I(C,z)=P_J(C,z),\\
 E_C=\Phi(z,B) & P_I(z,B)=P_J(z,B).
\end{array}
\]
The words \(W,B,C\) contain only \(x,y\), so \(E_B,E_C\) use only the
variables \(x,y,z\). At \(h(z)=B\) in \(E_B\), and at \(h(z)=C\) in \(E_C\),
we compare exactly the same words, \(P_I(C,B)\) and \(P_J(C,B)\).
Thus one failure, \(\Phi(C,B)\), accounts for both exclusions. The next
lemma proves this failure and the equalities required at the other candidates.

\begin{lemma}[When the two insertions agree]\label{lem:middle-test}
For every \(t\in\{x,y\}^*\), the words \(P_I(u,v)\) and \(P_J(u,v)\)
differ for \((u,v)=(F(t),t)\) and coincide for
\((u,v)\in\{(t,t),(t,F(t)),(F(F(t)),t)\}\).
\end{lemma}
\begin{proof}
When \(u=v=t\), both sides receive \(t\) in all 73 gaps. Consider \((u,v)=(F(t),t)\). At \(t=\eps\) this pair is \((A,\eps)\).
To recover \((F(t),t)\), insert \(t\) in the three gaps of \(A=xy\) and
in the single gap of \(\eps\). We show below that the same insertion
turns \(P_I(A,\eps)\) and \(P_J(A,\eps)\) into \(P_I(F(t),t)\) and
\(P_J(F(t),t)\). Any mismatch persists because corresponding letters
shift by the same amount on both sides. The other two cases are obtained
in the same way from \((\eps,A)\) and \((B,\eps)\), respectively.
Write \(T_t(s)\) for the word obtained by putting
\(t\) in \emph{every} gap of \(s\), including its two ends, with
\(T_t(\eps)=t\). Since \(A=xy\), we have \(T_t(A)=t\,x\,t\,y\,t=F(t)\).
For words \(p,q\) and a letter \(c\), we have
\(T_t(p\,c\,q)=T_t(p)\,c\,T_t(q)\).
The gap just before \(c\) is the last gap of \(p\), and the gap just
after \(c\) is the first gap of \(q\).
In \(B=A\,x\,A\,y\,A\), split at the \(x\) between the first two blocks
\(A\), then at the \(y\) between the last two. This gives
\[
\begin{aligned}
 T_t(B)
  &=T_t(A)\,x\,T_t(A\,y\,A)\\
  &=T_t(A)\,x\,T_t(A)\,y\,T_t(A)\\
  &=F(t)\,x\,F(t)\,y\,F(t)=F(F(t)).
\end{aligned}
\]
Likewise, applying \(T_t\) to \(P_K(u,v)\) and splitting at the letters \(c_i\) of \(W\)
replaces each inserted word \(g_i\) by \(T_t(g_i)\), giving
\begin{equation}\label{eq:uniform-gaps}
 T_t(P_K(u,v))=P_K(T_t(u),T_t(v)).
\end{equation}
Apply \(T_t\) to both \(P_I(u,v)\) and \(P_J(u,v)\). If these words are equal,
inserting the same word \(t\) in every gap of each gives equal words again.
If the original words first differ at position \(j\), the insertions shift
this first mismatch to position \(j+j|t|=j(|t|+1)\), since one copy of \(t\)
is inserted before each of the first \(j\) letters.

\smallskip\noindent\emph{The failing pair.}
Start with \((u,v)=(A,\eps)\). On the left the first eight letters of
\(W\) form \(B\), and gaps \(0,\ldots,8\) all receive \(A\). This gives the
prefix \(T_A(B)=C=B\,x\,B\,y\,B\). On the right the first 18 letters of
\(W\) are copied as \(B\,x\,B\,y\). Gaps 18 and 19 then receive \(A\), and
\(c_{19}=c_{20}=x\). Expanding the last \(B=A\,x\,A\,y\,A\) in the left
prefix gives
\[
\begin{aligned}
 P_I(A,\eps)&=B\,x\,B\,y\,A\,x\,A\ \boxed{y}\,\cdots,\\
 P_J(A,\eps)&=B\,x\,B\,y\,A\,x\,A\ \boxed{x}\,\cdots .
\end{aligned}
\]
There are 18 letters in \(BxBy\) and five in \(A\,x\,A\), so the boxed letters
are at position 24. By~\eqref{eq:uniform-gaps}, the pair
\((F(t),t)=(T_t(A),T_t(\eps))\) fails at position \(24(|t|+1)\).
For \(t=B\) this gives \((C,B)\) and position \(24(8+1)=216\).

\smallskip\noindent\emph{The two remaining pairs.}
Let \(\theta\) reverse a word over \(\{x,y\}\) and interchange \(x\) and
\(y\). The second line of \(W\) is \(\theta\) applied to the first, so
\(\theta(W)=W\). Since \(J=\{72-i:i\in I\}\), reflection sends the
gap at \(i\) to the gap at \(72-i\). Hence
\[
          P_J(u,v)=\theta(P_I(u,v))
          \quad\text{if }\theta(u)=u\text{ and }\theta(v)=v .
\]
For any word \(t\) over \(\{x,y\}\), possibly empty, reversing \(F(t)\)
and interchanging \(x\) and \(y\) gives
\[
 \theta(F(t))=\theta(t\,x\,t\,y\,t)
 =\theta(t)\,x\,\theta(t)\,y\,\theta(t)=F(\theta(t)).
\]
Thus if \(\theta(t)=t\), then \(\theta(F(t))=F(t)\).
Starting with \(\theta(\eps)=\eps\), we see in turn that \(\theta\) fixes
\(A=F(\eps)\), \(B=F(A)\), \(C=F(B)\), and \(D=F(C)\). It therefore suffices to expand the
left side at \((\eps,A)\) and \((B,\eps)\) and check that each is fixed by
\(\theta\).

Group consecutive gaps that receive the same word \(s\). A group of gaps
\([i,j]\) contributes \(T_s(c_{i+1}\cdots c_j)\), followed by
\(c_{j+1}\) if \(j<72\). The eight groups on the left give the following
factors, in order. A singleton gap has no intervening letters.
\[
\begin{array}{c@{\quad}cccccccc}
[i,j] & [0,17]&[18,18]&[19,24]&[25,33]&[34,37]&[38,38]&[39,54]&[55,72]\\
s     & u&v&u&v&u&v&u&v\\
c_{i+1}\cdots c_j & BxB&\eps&AyA&B&xA&\eps&ByAxAy&ByB\\
c_{j+1} & y&x&x&y&y&x&x&\text{--}
\end{array}
\]
For instance, the first group contributes \(BxB\) when \(u=\eps\)
and \(DxD\) when \(u=B\), because \(T_B(B)=D\). For \((u,v)=(\eps,A)\), the first four groups give
\(BxB\), \(A\), \(AyA\), and \(T_A(B)=C\), respectively. Together with
the intervening letters \(y,x,x\), they form the prefix
\[
 (BxB)\,y\,\underbrace{A\,x\,(AyA)}_{B}\,x\,C
 =\underbrace{(BxB)\,y\,B}_{C}\,x\,C=CxC .
\]
Multiplying the eight
factors and the separating letters gives
\[
\begin{array}{c@{\quad}l}
 (u,v)&P_I(u,v)\\ \hline
 (\eps,A)&(CxC)\,yx\,(AyA)\,xBy\,(AxA)\,yx\,(CyC)\\
 (B,\eps)&(DxD)\,yx\,C\,y\,(BxB)\,y\,C\,x\,C\,yx\,(DyD)
\end{array}
\]
In the first product, \(\theta\) exchanges the outer factors \(CxC,CyC\)
and the inner factors \(AyA,AxA\), and fixes \(yx\) and \(xBy\).
For the second, the middle factors satisfy \((BxB)yC=Cx(ByB)\) by
\(C=BxByB\). Thus its image under \(\theta\) gives the same product as well.
Applying \(T_t\) to the two equalities gives \(\Phi(t,F(t))\) and
\(\Phi(F(F(t)),t)\) by~\eqref{eq:uniform-gaps}.
\end{proof}

\section{Independence and common solutions}\label{sec:proof}
\begin{proof}[Proof of Theorem~\ref{th:main}]
Apply Lemma~\ref{lem:middle-test} to the four candidates.
For \(h(z)=B\), equation \(E_B\) gives the failing pair \((C,B)=(F(B),B)\),
while \(E_C\) gives \((B,B)\) and holds. For \(h(z)=C\), it is \(E_C\) that
gives \((C,B)\), while \(E_B\) gives \((C,C)\) and holds.

At \(h(z)=A\) the pairs for \(E_B,E_C\) are \((C,A)\) and \((A,B)\).
Both work because \(C=F(F(A))\) and \(B=F(A)\).
At \(h(z)=D\) the pairs are \((C,D)\) and \((D,B)\), and both work because
\(D=F(C)=F(F(B))\). Table~\ref{tab:lower} combines these results with
the tests for \(E_A,E_D\) in Lemma~\ref{lem:end-tests}.

\begin{center}
\begin{minipage}{\linewidth}\centering
\begin{tabular}{@{}crrrr@{}}\toprule
\((h(x),h(y),h(z))\)&\(E_A\)&\(E_B\)&\(E_C\)&\(E_D\)\\\midrule
\((x,y,A)\)&18&0&0&0\\
\((x,y,B)\)&0&216&0&0\\
\((x,y,C)\)&0&0&216&0\\
\((x,y,D)\)&0&0&0&54\\\bottomrule
\end{tabular}
\captionof{table}{A zero means that the substitution satisfies the equation.
A positive entry gives the position of the first mismatch, counting from one.}\label{tab:lower}
\end{minipage}
\end{center}

First consider the full system. For each \(w\in\{A,B,C,D\}\), the
substitution with \(h(z)=w\) fails \(E_w\) and satisfies
the other three equations. Thus every equation has a witness, and the four
equations are independent.

We now show that three independent equations can have a nonperiodic common
solution. Take the subsystem \(\{E_A,E_C,E_D\}\). The substitutions with
\(h(z)=A,C,D\) fail \(E_A,E_C,E_D\), respectively, and each satisfies the
other two equations. Thus the triple is independent. To solve all three
equations at once, take
\[
 h(x)=x,\qquad h(y)=y,\qquad h(z)=B.
\]
The entries for \(E_A,E_C,E_D\) under this substitution are all zero, so
\(h\) is a common solution of this triple. It is nonperiodic because
\(h(x)\) and \(h(y)\) are distinct letters and hence cannot both be powers
of the same word.

For any choice of three equations, let \(E_w\) be the equation outside
the triple. The substitution with \(h(z)=w\) solves all three and is
nonperiodic for the same reason. The other three substitutions witness
the independence of the triple. Since \(x,y,A,B,C,D\) are all nonempty,
both lower bounds hold in the free monoid and in the free semigroup.
\end{proof}

\section{Concluding remarks}\label{sec:conclusion}

Combining Theorem~\ref{th:main} with the upper bounds of Nowotka and
Saarela~\cite[Theorem~7.2]{NS22} and Saarela~\cite[Theorem~3]{Sa19} gives
\[
       3\le\IS'(3)\le17,\qquad 4\le\IS(3)\le18 .
\]
We have an argument for the matching upper bounds
\(\IS'(3)\le3\) and \(\IS(3)\le4\).
We plan to include the proof in the next version of this paper.

\section*{Acknowledgments}
This work was supported by JST BOOST, Grant Number \mbox{JPMJBS2406}.
OpenAI's ChatGPT assisted with the search for the construction, the checks
of finite word identities, and the preparation of the manuscript.

\end{document}